\documentclass[journal]{IEEEtran}
\IEEEoverridecommandlockouts
\usepackage{cite}
\usepackage{amsmath,amssymb,amsfonts}
\usepackage{algorithmic}
\usepackage{graphicx}
\usepackage{textcomp}
\usepackage{xcolor}

\newtheorem{definition}{Definition}
\newtheorem{theorem}{Theorem}
\newtheorem{lemma}{Lemma}
\newtheorem{corollary}{Corollary}
\newtheorem{remark}{Remark}

\begin{document}

\title{Uniform Hurwitz Stability of Polynomial Families with Unbounded Coefficients}

\author{Andrey~Korbin and Alexey~Egorov%
\thanks{A. Korbin and A. Egorov are with the Department of Control Theory, \\
Saint Petersburg State University, Saint Petersburg, Russia \\
(e-mail: korbin.andrey@gmail.com; alexey.egorov@spbu.ru).}}

\maketitle


\begin{abstract}
We consider the problem of exponential stability of an evolution equation with memory
for kernels annihilated by a linear differential operator with constant
coefficients. The Fourier method reduces the question to a family of polynomials
whose coefficients grow with the eigenvalues of the spatial operator. 
Exponential decay of the distributed system then requires the roots of all members
of this unbounded family to lie in the left half-plane and be separated
from the imaginary axis by a common margin, a property we call
uniform Hurwitz stability, which is strictly stronger than the Hurwitz
stability of every member. We obtain necessary and sufficient conditions for
it in terms of the coefficients. The criterion requires no computation of roots
and no assumptions of sign, monotonicity, or integrability of the kernel.
Applied to heat and wave equations with memory,
the criterion yields a spectral condition necessary for exponential decay. It
reproduces the known conditions for a single-exponential kernel and settles it in
cases with sign-changing and multi-exponential kernels, for which explicit root analysis is not feasible.
\end{abstract}

\section{Introduction}
Equations with memory arise in many fields: in the theory of
viscoelastic materials~\cite{dafermos1970asymptotic}, in heat conduction with
finite wave speed~\cite{gurtin1968general}, and in control loops whose
actuation possesses inertia~\cite{engler2006some}. The stability of such equations 
has been studied by many authors. There are two approaches. Energy methods
\cite{dafermos1970asymptotic, rivera2007asymptotic} usually impose a package of
sign, monotonicity, convexity, and integrability conditions on the kernel. Spectral methods
\cite{liu1996type, chen2009uniform, chang2018uniform, li2018stability,
li2024necessary} can eliminate these assumptions for certain kernel classes, but their decisive
step is an explicit computation of the roots of the modal characteristic equations
\cite{liu1996type, li2024necessary, chang2018uniform}. Since the degree of the characteristic
polynomials grows with the complexity of the kernel, this becomes impractical 
for kernels giving polynomials of degree above $3$.

The present paper proposes a criterion that avoids the roots computation. As
recalled in Section~\ref{sec:motivation}, the Fourier method turns the
stability problem into a question about a family of characteristic
polynomials whose coefficients are governed by the spectrum of the spatial
operator and are therefore usually unbounded. What has to be verified for exponential
decay is that the roots of all members of this family lie in the left half-plane and 
are separated from the imaginary axis by a common margin. We call this property uniform Hurwitz
stability (see Definition~\ref{def:uh}). We obtain necessary and sufficient 
conditions for such a family to be uniformly Hurwitz stable in terms of coefficients,
which eliminates the need to find the roots explicitly.

The paper is organized as follows. Section~\ref{sec:motivation} describes the
class of equations with memory under consideration and reduces their stability
analysis to a polynomial family. Section~\ref{sec:problem_statement} states the
problem for such families. Section~\ref{sec:second_degree_case} treats the
quadratic case, where the ideas of the argument are visible.
Section~\ref{sec:general_case} contains the main result for the general case.
Section~\ref{sec:applications} returns to equations with memory. 
Proofs of the main result is presented in the appendix.

\emph{Notation.} In this paper $L^2([0,1])$ is the Lebesgue space of real square-integrable functions
on $[0,1]$, and $H_0^1([0, 1])$ is the Sobolev space of real square-integrable functions
with square-integrable weak derivative and such that $u(0)=u(1)=0$.
We denote by $\langle \cdot, \cdot \rangle$
the inner product in $L^2([0, 1])$, that is for $u, v \in L^2([0, 1])$:
\[
\langle u, v \rangle = \int_0^1 u(x) v(x) \, dx.
\]
We also use $\Delta$ for the Laplace operator, $\Re(\cdot)$ for the real part of a complex number,
and $\widehat{(\cdot)}$ for the Laplace image.

\section{Equations with memory} \label{sec:motivation}

\subsection{The class of equations}
We consider the wave equation with memory
\begin{equation} \label{eq:pde_wave}
\begin{cases}
    u_{tt} - \Delta u = \displaystyle\int_0^t M(t-\tau)\Delta u(x, \tau) \, d\tau, \\
    \hfill (x, t) \in (0, 1) \times (0, +\infty), \\
    u(0, t) = u(1, t) = 0, \quad t \in [0, +\infty), \\
    u(x, 0) = u_0(x), \quad u_t(x, 0) = u_1(x), \quad x \in [0, 1],
\end{cases}
\end{equation}
with $u_0 \in H_0^1([0, 1])$, $u_1 \in L^2([0, 1])$, and the heat equation with
memory
\begin{equation} \label{eq:pde_heat}
\begin{cases}
    u_t - \Delta u = \displaystyle\int_0^t M(t-\tau) u(x, \tau) \, d\tau, \\
    \hfill (x, t) \in (0, 1) \times (0, +\infty), \\
    u(0, t) = u(1, t) = 0, \quad t \in [0, +\infty), \\
    u(x, 0) = u_0(x), \quad x \in [0, 1],
\end{cases}
\end{equation}
with $u_0 \in L^2([0, 1])$. Both studied in~\cite{li2018stability, li2024necessary} for the kernel
$M(t) = \beta e^{\alpha t}$, where it was shown that exponential stability holds for~\eqref{eq:pde_wave} if and only if $\alpha<\beta<0$, and for
\eqref{eq:pde_heat} if and only if $\alpha<0$ and $\lambda_1\alpha + \beta<0$,
$\lambda_1 = \pi^2$ being the smallest eigenvalue of $-\Delta$.

Throughout the paper, we assume that the kernel is annihilated by a linear
differential operator with constant coefficients, that is
\begin{equation} \label{eq:kernel}
\mathcal{N}M = 0 \quad
\mathcal{N} = \frac{d^m}{dt^m} + c_1\frac{d^{m-1}}{dt^{m-1}} + \ldots + c_m \operatorname{id},
\end{equation}
where $\operatorname{id}$ is an identity operator, $c_j \in \mathbb{R}$.
Equivalently, $M$ is a finite linear combination of terms
$t^je^{\rho t}$, $t^je^{\rho t}\cos \omega t$, and $t^je^{\rho t}\sin \omega t$.
No sign, monotonicity, or integrability conditions are imposed. Writing
$p_\mathcal{N}$ for the characteristic polynomial of $\mathcal{N}$, the Laplace
image of the kernel is the irreducible fraction
\begin{equation} \label{eq:Mhat}
\widehat{M}(s) = \frac{q(s)}{p_\mathcal{N}(s)}, \quad
\deg q < \deg p_\mathcal{N} = m.
\end{equation}

\subsection{Reduction to a polynomial family}
Let $\phi_k$ be the eigenfunctions of $-\Delta$ with
the eigenvalues $\lambda_k$; that is $\phi_k(x) = \sqrt{2}\sin(k\pi x)$ 
and $\lambda_k = \pi^2k^2$, $k \in \mathbb{N}$. The following representations can be obtained
\[
\left\{
\begin{aligned}
&u(x, t) = \sum_{k=1}^\infty g_k(t) \phi_k(x), \\
&u_0(x) = \sum_{k=1}^\infty u_{0k} \phi_k(x), \\
&u_1(x) = \sum_{k=1}^\infty u_{1k} \phi_k(x),
\end{aligned}
\right.
\]
where $g_k(t) = \langle u(\cdot, t), \phi_k \rangle$, 
$u_{0k} = \langle u_0, \phi_k \rangle$, $u_{1k} = \langle u_1, \phi_k \rangle$. 
Substituting them into equation~\eqref{eq:pde_wave} gives
\begin{equation} \label{eq:mode}
\begin{cases}
\ddot{g}_k(t) + \lambda_k g_k(t) + \displaystyle\int_0^t \lambda_k M(t-\tau) g_k(\tau) \, d\tau = 0, \\
g_k(0) = u_{0k}, \quad \dot{g}_k(0) = u_{1k}.
\end{cases}
\end{equation}
The Laplace transform of~\eqref{eq:mode} gives, for every $k \in \mathbb{N}$,
\begin{equation} \label{eq:ghat}
\widehat{g}_k(s) = \frac{(u_{0k}s+u_{1k})\,p_\mathcal{N}(s)}{P_k(s)},
\end{equation}
where
\begin{equation} \label{eq:P_k_wave}
P_k(s) = (s^2+\lambda_k)\,p_\mathcal{N}(s) + \lambda_k\, q(s)
\end{equation}
is a monic real polynomial of degree $m+2$. For the heat equation~\eqref{eq:pde_heat}
the same computation gives
\begin{equation} \label{eq:P_k_heat}
P_k(s) = (s+\lambda_k)\,p_\mathcal{N}(s) - q(s),
\end{equation}
of degree $m+1$. For instance, $M(t) = \beta e^{\alpha t}$ yields the cubic
polynomials
\begin{equation} \label{polynomial_for_one_exponential_kernel_wave}
P_k(s) = s^3 - \alpha s^2 + \lambda_k s + \lambda_k(\beta-\alpha)
\end{equation}
for~\eqref{eq:pde_wave} and the quadratic ones
\begin{equation} \label{polynomial_for_one_exponential_kernel_heat}
P_k(s) = s^2 + (\lambda_k - \alpha)s - (\beta + \lambda_k\alpha)
\end{equation}
for~\eqref{eq:pde_heat}, which are the characteristic equations analyzed in
\cite{li2024necessary}.

\subsection{What has to be verified}
The coefficients of $P_k$ depend on $\lambda_k$ and therefore
form an unbounded set as $k$ ranges over $\mathbb{N}$, and hence the roots may
approach the imaginary axis arbitrarily closely, which precludes exponential stability.
For example, in~\cite{li2018stability} the heat equation~\eqref{eq:pde_heat} with a 
constant kernel was considered. It was shown there that if the kernel is negative, 
the heat equation is only polynomially stable, but not exponentially stable, even though
every polynomial in the corresponding family has roots with strongly negative real parts. 
Thus, for exponential stability of~\eqref{eq:pde_wave} and~\eqref{eq:pde_heat} it is not enough
that every $P_k$ be Hurwitz stable. All their roots must lie in the left half plane
and be bounded away from the imaginary axis with a common margin $\delta$. We call this uniform
Hurwitz stability of the family (see Definition~\ref{def:uh}). The condition is
necessary, since the roots of $P_k$ are poles of~\eqref{eq:ghat} and therefore
belong to the spectrum of the equation. 
Sufficiency is a more delicate question, and it has been proved only for particular kernels.
For a Volterra equation similar to~\eqref{eq:pde_heat},
with an abstract linear operator $A$ instead of $\Delta$,
sufficiency was proved under some additional assumptions on the operator $A$
in~\cite[Th.~3.4]{chen2009uniform} for $M(t)=\beta e^{\alpha t}$
and in~\cite[Th.~2.4]{chang2018uniform} for $M(t)=\beta t^{\mu-1}e^{\alpha t}/\Gamma(\mu)$.
In both cases, the spectral assumption is exactly uniform Hurwitz stability
of the corresponding polynomial family (in the second case, for natural $\mu$).
For an abstract viscoelastic equation with memory over
the whole past and a kernel of Maxwell type, the spectrum determined growth property
was proved in~\cite[Th.~3.1]{liu1996type}, which in our terms means that uniform Hurwitz
stability is sufficient. For equations~\eqref{eq:pde_wave} and~\eqref{eq:pde_heat} with
$M(t)=\beta e^{\alpha t}$, necessary and sufficient conditions for exponential stability
were obtained in~\cite[Th.~1.1, 1.4]{li2024necessary} from an analysis of the roots of
the polynomials~\eqref{polynomial_for_one_exponential_kernel_wave}
and~\eqref{polynomial_for_one_exponential_kernel_heat}. As shown in
Section~\ref{sec:applications}, these conditions coincide with the conditions of
uniform Hurwitz stability of the corresponding families. Whether uniform Hurwitz
stability implies exponential stability for an arbitrary kernel
satisfying~\eqref{eq:kernel} requires a separate study and is beyond the scope of this
paper. Here we concentrate on verifying uniform Hurwitz stability itself, which is
necessary for every such kernel.

The degree of $P_k$ grows with the complexity of the
kernel, and an explicit root analysis, feasible for degree $3$, becomes
impractical already for degree $4$. So, a criterion stated in terms of the
coefficients is needed. This is the subject of the present paper.

\section{Problem statement} \label{sec:problem_statement}
We consider a family $\mathcal{F}$ of polynomials
\begin{equation} \label{eq:polynomial}
p_\mathbf{q}(x) = x^n + a_1x^{n-1} + a_2x^{n-2} + \ldots + a_{n-1}x + a_n,
\end{equation}
where the coefficient vector $\mathbf{q} = (a_1, a_2,\ldots, a_n)$ 
ranges over an arbitrary $Q \subset \mathbb{R}^n$, $n \ge 2$.

\begin{definition} \label{def:uh}
The family $\mathcal{F}$ is said to be \emph{uniformly Hurwitz stable} 
if there exists $\delta > 0$ 
such that for every $\mathbf{q} \in Q$ and all $i$, $\Re(r_i) < -\delta$, 
where $\{r_i\}_1^n$ are the roots of $p_\mathbf{q}$.
\end{definition}

Due to the continuous dependence of the roots on the coefficients, in the case of a compact set,
uniform Hurwitz stability is equivalent to the Hurwitz stability of every polynomial of the family,
and in this form, the problem has been studied in detail in robust control 
\cite{Kharitonov1978, bartlett1988root}. For a bounded set, 
this is equivalent to Hurwitz stability for polynomials with coefficients from
the closure and thus is of little interest. In the case of an unbounded set, 
in addition to the Hurwitz stability of all polynomials in the family, some non‑trivial 
additional conditions are required to guarantee uniform Hurwitz stability. 
The main purpose of this research is to find these conditions.

Throughout the paper, we denote by $\delta^*$ the supremum of all $\delta$ from Definition~\ref{def:uh}. 
We set $\delta^*=0$ if $p_\mathbf{q}$ is Hurwitz stable over $Q$, but no such positive $\delta$ exists.

\section{Second degree case} \label{sec:second_degree_case}
To illustrate ideas, we start with the quadratic polynomials.
The family of polynomials~\eqref{eq:polynomial} becomes:
\[
p_\mathbf{q}(x) = x^2 + a_1x + a_2, \quad \mathbf{q}=(a_1, a_2) \in Q.
\]
It is well-known that in this case, every polynomial from $\mathcal{F}$ is Hurwitz stable
if and only if the coefficients are positive. Obviously, for uniform Hurwitz stability, 
the coefficients must be bounded away from zero. But this is not sufficient. Necessary and
sufficient conditions are given by the following lemma.
\begin{lemma} \label{lem:second_degree_case}
The family of quadratic polynomials $p_\mathbf{q}$ is uniformly Hurwitz stable if and only if
\[
\varepsilon_1 = \inf_Q \frac{a_1}{2} >0, \quad \varepsilon_2 = \inf_Q \frac{a_2}{a_1} > 0.
\]
\end{lemma}
\begin{IEEEproof}
Consider the polynomials obtained by shifting the roots by a positive $\delta$ to the right:
\[
f_\mathbf{q}(z)= p_\mathbf{q}(z-\delta) = z^2 + b_1z + b_2,
\]
where $b_1 = a_1-2\delta$, $b_2 = a_2-a_1\delta+\delta^2$.
It is obvious that uniform Hurwitz stability of $p_\mathbf{q}$ over $Q$ is equivalent to
Hurwitz stability of $f_\mathbf{q}$ for every $\mathbf{q} \in Q$ for some positive $\delta$. 
Thus, the necessary and sufficient condition is the following:
\begin{equation}
\tag{*} \label{*}
\textit{There exists $\delta>0$ such that $b_1 > 0$, $b_2 > 0$ over $Q$.}
\end{equation}
This statement is used to prove the lemma.

\textit{Sufficiency:} Let the conditions of the lemma hold. According to~\eqref{*}, 
it is sufficient to find $\delta>0$ such that $b_1, \, b_2>0$ over $Q$. 
Set $\delta= \min \{\varepsilon_1, \varepsilon_2\}$. Then
\[
b_1 = a_1 - 2\delta \ge a_1 - \frac{a_1}{2} = \frac{a_1}{2} > 0.
\]
And
\[
b_2 = a_2 - a_1 \delta + \delta^2 > a_2 - a_1 \frac{a_2}{a_1} = 0. 
\]
So such $\delta$ is valid, and the sufficiency is proven.

\textit{Necessity:} Assume that such $\delta>0$ exists. Then, by~\eqref{*}, for such $\delta$, we have:
\[
b_1 = a_1-2\delta>0 \implies \frac{a_1}{2} > \delta >0 \implies \inf_Q \frac{a_1}{2} > 0,
\]
and
\[
b_2 = a_2 - a_1\delta + \delta^2 > 0 \implies a_2 > a_1\delta - \delta^2,
\]
from which, using the first inequality,
\[
\frac{a_2}{a_1} > \frac{a_1 \delta -\delta^2}{a_1} > \delta - \frac{\delta^2}{2\delta} = \frac{\delta}{2}.
\]
Thereby, the necessity is proven.
\end{IEEEproof}

\section{General case} \label{sec:general_case}
Similarly to the previous section, consider the polynomials obtained by shifting the roots by $\delta>0$:
\begin{align*}
f_\mathbf{q}(z) &= p_\mathbf{q}(z-\delta) = (z-\delta)^n + a_1(z-\delta)^{n-1} + \ldots + a_n \\
&= z^n + (a_1 - n\delta)z^{n-1} \\
& \quad + \left(a_2 - a_1(n-1)\delta + \tfrac{n(n-1)}{2}\delta^2\right)z^{n-2} + \ldots \\
&= z^n + b_1 z^{n-1} + \ldots + b_n,
\end{align*}
where
\begin{equation} \label{eq:b_k}
b_k = \sum_{j=0}^{k}(-1)^j\binom{n-k+j}{j}a_{k-j}\delta^j, \quad k=\overline{1, n}
\end{equation}
with $a_0 = 1$.
The uniform Hurwitz stability of polynomials $p_\mathbf{q}$ is equivalent to the ordinary
Hurwitz stability of polynomials $f_\mathbf{q}$ over $Q$ for sufficiently small $\delta>0$.
Therefore, the Hurwitz criterion~\cite[Ch.~XV, \S6]{gantmakher1959theory} can be used.

Consider the Hurwitz matrix for $f_\mathbf{q}$:
\begin{equation} \label{eq:H-shifted}
\widetilde{H} =
\begin{pmatrix}
    b_1 & 1 & 0 & 0 & 0 & 0 & \dots & 0 \\
    b_3 & b_2 & b_1 & 1 & 0 & 0 & \dots & 0 \\
    b_5 & b_4 & b_3 & b_2 & b_1 & 1 & \dots & 0\\
    \dots & \dots & \dots & \dots & \dots & \dots & \dots & \dots \\
    0 & 0 & 0 & 0 & 0 & 0 & \dots & b_n
\end{pmatrix}.
\end{equation}
Let $\widetilde{\Delta}_k(\delta)$ be the $k$-th principal minor of $\widetilde{H}$. 
This is a polynomial in $\delta$, which can be written in the form
\begin{equation} \label{eq:Delta}
\widetilde{\Delta}_k(\delta) =  \Delta_k - \Delta_k'\delta +... + (-1)^{m_k}\Delta_k^{(m_k)}\delta^{m_k},
\end{equation}
where $\Delta_k$ is the $k$-th Hurwitz determinant for $p_\mathbf{q}$.
Instead of $\widetilde{\Delta}_n(\delta) = b_n(\delta)\widetilde{\Delta}_{n-1}(\delta)$, 
we will consider $b_n(\delta)$ as a polynomial in $\delta$, which can be written in a similar form
\begin{multline} \label{eq:b}
b_n(\delta) = f_\mathbf{q}(0) = p_\mathbf{q}(-\delta) \\
=  a_n - a_{n-1} \delta + \ldots + (-1)^n\delta^n.
\end{multline}

\begin{theorem} \label{th:main}
The family $\mathcal{F}$ of polynomials~\eqref{eq:polynomial} is uniformly Hurwitz stable if and only if 
\begin{enumerate}
    \item $p_\mathbf{q}$ is Hurwitz stable for every coefficient vector in $Q$,
    \item \[
    \varepsilon_1 = \inf_Q \frac{\Delta_{n-1}}{\Delta_{n-1}'} > 0, \ \varepsilon_2 = \inf_Q \frac{a_n}{a_{n-1}} > 0.
    \]
\end{enumerate}
\end{theorem}

The proof of the theorem is given in the appendix.

\begin{remark} \label{rem:Delta_prime_computation}
The quantity $\Delta_{n-1}'$ can be evaluated as follows.
Consider the polynomial
\[
p'_\mathbf{q}(x) = 0x^n + nx^{n-1} + (n-1)a_1x^{n-2} + \ldots + 2a_{n-2}x + a_{n-1}
\]
with a formally zero coefficient of $x^n$. Then we construct the Hurwitz matrix 
for $p'_\mathbf{q}(x)$, considering it as a polynomial of $n$-th degree:
{\small\setlength{\arraycolsep}{2.3pt}
\begin{multline*}
H' = \\
\begin{pmatrix}
    n & 0 & 0  & 0 & 0 & \ldots  & 0 \\
    (n-2)a_2 & (n-1)a_1 & n & 0 & 0 &  \ldots & 0 \\
    (n-4)a_4 & (n-3)a_3 & (n-2)a_2 & (n-1)a_1 & n &  \ldots & 0\\
    \ldots & \ldots & \ldots & \ldots & \ldots & \ldots &  \ldots \\
    0  & 0 & 0 & 0 & 0 &  \ldots & a_{n-1}
\end{pmatrix}.
\end{multline*}}

Let $H$ be the Hurwitz matrix for $p_\mathbf{q}$:
\[ H =
\begin{pmatrix}
    a_1 & 1 & 0 & 0 & 0 & \ldots & 0 \\
    a_3 & a_2 & a_1 & 1 & 0 & \ldots & 0 \\
    \ldots & \ldots & \ldots & \ldots & \ldots & \ldots & \ldots \\
    0 & 0 & 0 & 0 & 0 & \ldots & a_n
\end{pmatrix}
\]

Let $M$ and $M'$ be the leading principal submatrices of size $n-1$ for $H$ and $H'$, 
respectively. Then,
\[
\Delta_{n-1}' = \left|
\begin{matrix}
M_1' \\ M_2 \\ \cdots \\ M_{n-1}
\end{matrix} \right| +
\left|
\begin{matrix}
M_1 \\ M_2' \\ \cdots \\ M_{n-1}
\end{matrix} \right| + \ldots +
\left|
\begin{matrix}
M_1 \\ M_2 \\ \cdots \\ M_{n-1}'
\end{matrix} \right|,
\]
where $M_i$ and $M_i'$ are the $i$-th rows of $M$ and $M'$, respectively.
This algorithm is a direct consequence of the equalities
\[
\Delta_{n-1}' = -\dfrac{d}{d\delta}\widetilde{\Delta}_{n-1}(\delta),
\]
\eqref{eq:b_k},~\eqref{eq:H-shifted}, and the formula for the derivative of the determinant.
For low degrees ($n = 2, 3, 4$) it gives
\[
\Delta_1' = 2, \quad \Delta_2' = 2(a_1^2+a_2), \quad
\Delta_3' = 2a_1(a_1a_3+a_2^2-4a_4).
\]
\end{remark}

\begin{remark} \label{rem:small_n}
For $n=2$ the criterion reduces to Lemma~\ref{lem:second_degree_case}, 
where the second condition implies the first. 
For $n=3$ it reads
\[
\varepsilon_1 = \inf_Q \frac{a_1a_2-a_3}{2(a_1^2+a_2)} > 0, \quad
\varepsilon_2 = \inf_Q \frac{a_3}{a_2} > 0,
\]
and again implies the first condition, provided that $a_1$ and $a_2$ are positive over $Q$.
For $n = 4$
\[
\varepsilon_1 = \inf_Q \frac{a_3(a_1a_2-a_3)-a_1^2a_4}{2a_1(a_1a_3+a_2^2-4a_4)}, \quad
\varepsilon_2 = \inf_Q \frac{a_4}{a_3},
\]
and, unlike the cases $n=2,3$, the first condition of Theorem~\ref{th:main} cannot be
omitted even if all coefficients are positive. For instance, for $Q=\{(1,1,1,1)\}$,
\[
p_\mathbf{q}(x)=x^4+x^3+x^2+x+1=\frac{x^5-1}{x-1},
\]
we have $\Delta_3 = -1$, $\Delta'_3 = -4$, and hence $\varepsilon_1=1/4>0$ and $\varepsilon_2=1>0$.
But, since $\Delta_2 = 0$ and $\Delta_3<0$, $p_\mathbf{q}$ is not Hurwitz stable and
its roots $e^{\pm 2\pi i/5}$ lie in the right half-plane.
\end{remark}

\begin{remark} \label{rem:delta-star-estimates}
  Some rough two-sided estimates for optimal margin $\delta^{*}$ can be obtained. For $n \ge 3$:
  \[
    \varepsilon \le \delta^{*} \le \frac{n(n-1)}{2}\varepsilon
  \]
  For $n=2$: \( \varepsilon \le \delta^{*} \le 2\varepsilon \). This is shown in the Corollary \ref{col:delta-estimates} after the Theorem \ref{th:main} in Appendix.
\end{remark}

\begin{remark} \label{rem:countable_set}
For countable set $Q = \{\mathbf{q}_k\}_{k=1}^\infty$, the infimums in the
second condition of Theorem~\ref{th:main} can be replaced by the lower limits
as $k \to \infty$ (or the ordinary limits if they exist), since by Lemma~\ref{lem:denominators_positivity},
the first condition guarantees that the ratios are positive for every $k$.
\end{remark}

\begin{remark} \label{rem:polinomial_in_k_coefficients}
Consider a countable set $Q = \{\mathbf{q}_k\}_{k=1}^\infty$ as in
Remark~\ref{rem:countable_set}, assuming that the components of $\mathbf{q}_k$ are
polynomial in $k$, as in the families~\eqref{eq:P_k_wave} and~\eqref{eq:P_k_heat}.
Then the Hurwitz determinants $\Delta_j = \Delta_j(k)$, $j = \overline{1, n}$,
are polynomials in $k$ with real coefficients, and the first condition of
Theorem~\ref{th:main} requires them to be positive for every
$k = 1, 2, \dots$. All roots of $\Delta_j(k)$ lie in the disk $|k| < C_j$,
where $C_j$ is Cauchy's bound~\cite{hirst1997bounding}, so for $k \ge C_j$
the sign of $\Delta_j(k)$ coincides with the sign of its leading coefficient.
Hence, the first condition holds if and only if the leading coefficients of
all $\Delta_j(k)$ are positive and $\Delta_j(k) > 0$ for the finitely many
$k \le \max_j C_j$. Thus, together with Remark~\ref{rem:countable_set},
the uniform Hurwitz stability can be verified in a finite number of steps.
\end{remark}

\section{Applications} \label{sec:applications}
We now apply the results to the equations of Section~\ref{sec:motivation}. 
We reproduce results of~\cite{li2024necessary}
without explicit finding roots, the
verification uses only the coefficients of~\eqref{eq:P_k_wave} or
\eqref{eq:P_k_heat}. We show that the method works for more complex kernels also.

\subsection{Heat equation with an exponential memory kernel}
Let $M(t) = \beta e^{\alpha t}$ in~\eqref{eq:pde_heat}. The characteristic 
polynomials~\eqref{polynomial_for_one_exponential_kernel_heat} have coefficients
\[
a_1 = \lambda_k - \alpha, \qquad a_2 = -(\beta + \lambda_k \alpha),
\]
and Lemma~\ref{lem:second_degree_case} applies directly. Since
$\lambda_k \to \infty$, the first infimum is attained at $k=1$,
\[
\varepsilon_1 = \frac{\lambda_1-\alpha}{2} > 0 \iff \alpha < \lambda_1 .
\]
For the second one, the function $\lambda \mapsto (-\beta-\lambda\alpha)/(\lambda-\alpha)$
is monotone, and tends to $-\alpha$, whence
\[
\varepsilon_2 = \min\left\{
\frac{-\beta-\lambda_1\alpha}{\lambda_1-\alpha}, \ -\alpha \right\},
\]
which is positive if and only if $\alpha<0$ and $\lambda_1\alpha+\beta<0$.
These two conditions imply $\alpha<\lambda_1$, so by Lemma
\ref{lem:second_degree_case} the family is uniformly Hurwitz stable exactly
when they hold. This coincides with~\cite[Th.~1.1]{li2024necessary}.

\subsection{Wave equation with an exponential kernel}
Let $M(t) = \beta e^{\alpha t}$ in~\eqref{eq:pde_wave}. The characteristic 
polynomials~\eqref{polynomial_for_one_exponential_kernel_wave} have coefficients
\[
a_1 = -\alpha, \quad a_2 = \lambda_k, \quad a_3 = \lambda_k(\beta-\alpha).
\]
Hence, $\Delta_2 = a_1a_2-a_3 = -\lambda_k\beta$ and, by Remark
\ref{rem:Delta_prime_computation}, $\Delta_2' = 2(\alpha^2+\lambda_k)$, so that
\begin{equation*}
\varepsilon_1 = \inf_k \frac{-\beta\lambda_k}{2(\alpha^2+\lambda_k)}
= \frac{-\beta\lambda_1}{2(\alpha^2+\lambda_1)}, \quad
\varepsilon_2 = \beta - \alpha .
\end{equation*}
Both are positive exactly when $\beta<0$ and $\beta>\alpha$, and these
inequalities force $a_1 = -\alpha>0$, so that the first condition of Theorem
\ref{th:main} holds as well. Thus, the family is uniformly Hurwitz stable if
and only if $\alpha<\beta<0$, which coincides with~\cite[Th.~1.4]{li2024necessary},
obtained there by Cardano's formula and an asymptotic analysis of the three
roots.

\subsection{A sign-changing kernel}
Consider in~\eqref{eq:pde_wave} the kernel
\[
M(t) = e^{-2t} - 4e^{-3t},
\]
which changes sign on $[0, +\infty)$, so no
classical assumptions hold. Here $p_\mathcal{N}(s) = (s+2)(s+3)$ and
$q(s) = -3s-5$, so that~\eqref{eq:P_k_wave} gives
\[
P_k(s) = s^4 + 5s^3 + (6+\lambda_k)s^2 + 2\lambda_ks + \lambda_k .
\]
All the coefficients are positive, and
\[
\Delta_2 = 5(6+\lambda_k) - 2\lambda_k = 30+3\lambda_k > 0,
\]
\[
\Delta_3 = 2\lambda_k\Delta_2 - 25\lambda_k = 6\lambda_k^2 + 35\lambda_k > 0,
\]
so the first condition of Theorem~\ref{th:main} holds for every
$\lambda_k>0$. By Remark~\ref{rem:Delta_prime_computation},
$\Delta_3' = 10(\lambda_k^2+18\lambda_k+36)$, whence
\[
\varepsilon_1 = \inf_k \frac{6\lambda_k^2+35\lambda_k}{10(\lambda_k^2+18\lambda_k+36)} >0, \quad
\varepsilon_2 = \frac{\lambda_k}{2\lambda_k} = \frac{1}{2} >0.
\]
The family is therefore uniformly Hurwitz stable.

\subsection{Sums of exponentials do not decouple}
For a kernel that is a sum of exponentials $M(t) = \sum_i \beta_i e^{\alpha_i t}$,
it is tempting to verify the conditions for each summand separately.
This does not work. The following counterexample shows this. Consider in~\eqref{eq:pde_wave}
\[
M(t) = -e^{-2t} - 3e^{-4t} .
\]
Each pair, $(-2, -1)$ and $(-4, -3)$, satisfies
$\alpha_i<\beta_i<0$, ${i=1, 2}$, and, by~\cite[Th. 1.4]{li2024necessary}, 
there is exponential stability for each exponential kernel separately.
For the sum, however, $p_\mathcal{N}(s) = (s+2)(s+4)$ and
$q(s) = -4s-10$, so that each characteristic polynomial
\[
P_k(s) = s^4+6s^3+(8+\lambda_k)s^2 + 2\lambda_ks - 2\lambda_k
\]
has a negative coefficient and therefore is not Hurwitz stable, and thus there is no exponential stability.

\section{Conclusion}
The stability analysis of an evolution equation with memory, whose kernel is
annihilated by a constant coefficient differential operator, reduces to the
uniform Hurwitz stability of an unbounded family of characteristic
polynomials. The necessary and sufficient conditions for uniform Hurwitz stability 
have been obtained in terms of coefficients, which requires no explicit computation of roots. 
It is worth noting that for an arbitrary set of coefficients, verifying the first condition 
of Theorem~\ref{th:main} may be a non‑trivial task. In the future, it would be possible to find similar 
conditions in terms of matrices rather than polynomials, which could expand the scope of application and 
possibly simplify the verification of the first condition of the theorem.

\appendix
\section*{Proof of Theorem~\ref{th:main}}

\begin{lemma}
Let $p_\mathbf{q}$ be Hurwitz polynomials. Denote by $\delta_k^*(\mathbf{q})$ the least real 
root of $\widetilde{\Delta}_k(\cdot)$, $k=\overline{1, n-1}$, and by $\delta^*_n(\mathbf{q})$ the least 
real root of $b_n(\cdot)$. If $\widetilde{\Delta}_{n-1}(\cdot)$ or $b_n(\cdot)$ does not have 
a real root we set $\delta_k^* = +\infty$. Then
\begin{equation} \label{eq:delta_star}
\delta^* = \inf_Q \min_k \delta^*_k(\mathbf{q}) = \min_k \inf_Q \delta^*_k(\mathbf{q}).
\end{equation}
\end{lemma}
\begin{IEEEproof}
According to the definition of $\delta^*$ (see Section~\ref{sec:problem_statement}), we conclude 
that $\delta^*$ is the maximum possible value such that for $\delta<\delta^*$, $\widetilde{\Delta}_k(\delta) > 0$ 
over $Q$. Then, it follows directly from the definitions of $\delta^*_k(\mathbf{q})$ that 
for every $k$ and $\mathbf{q} \in Q$, $\delta^*_k(\mathbf{q}) \ge \delta^*$. 
Then $\inf_Q \min_k \delta^*_k(\mathbf{q}) \ge \delta^*$. 
The condition that $\delta^*$ is the maximum possible value gives equality.
\end{IEEEproof}

\begin{lemma} \label{lem:roots}
Polynomials $b_n(\cdot)$ and $\widetilde{\Delta}_{n-1}(\cdot)$ 
have roots $\{-r_i\}_1^n$ and $\left\{ -\dfrac{r_i+r_j}{2} \right\}_{1 \le i < j \le n}$, 
respectively, where $\{ r_i \}_1^n$ are the roots of $p_\mathbf{q}$.
\end{lemma}
\begin{IEEEproof}
As $b_n(\delta) = f_\mathbf{q}(0) = p_\mathbf{q}(-\delta)$, it has roots $\{ -r_i \}_1^n$.

Orlando's formula~\cite[Ch.~XV, \S7]{gantmakher1959theory} applied to $f_\mathbf{q}$, which has roots $\{r_i + \delta\}_1^n$, gives
\begin{equation} \label{eq:Orlando}
\widetilde{\Delta}_{n-1}(\delta) = (-1)^{\frac{n(n-1)}{2}}\prod_{1 \le i<j \le n}(r_i + r_j + 2\delta),
\end{equation}
from which we conclude that it has roots as stated in the lemma.
\end{IEEEproof}

\begin{lemma} \label{lem:ness}
Let $g(\cdot)$ be a real polynomial of degree $l > 0$ with roots $\{\rho_i\}_1^l$, written in the form
\[
g(x) = c_0 - c_1x + c_2x^2 - ... + (-1)^l c_lx^l
\]
such that for some ${\delta>0}$, ${\Re(\rho_i) \ge \delta}$ for all $i$. Then ${\dfrac{c_0}{c_1} \ge \dfrac{\delta}{l}}$.
\end{lemma}
\begin{IEEEproof}
Factoring the polynomial into linear factors, we derive
\begin{equation} \label{eq:c_0}
c_0 = g(0) = \left. c_l \prod_{i=1}^l (\rho_i - x) \right|_{x=0} = c_l \prod_{i=1}^l \rho_i,
\end{equation}
\begin{multline} \label{eq:c_1}
c_1 = \left. -\frac{d}{dx}g(x) \right|_{x=0} = \left. c_l \sum_{i=1}^{l}\frac{1}{\rho_i-x} \prod_{j=1}^{l} (\rho_j - x) \right|_{x=0}
\\
= c_l \sum_{i=1}^{l}\frac{1}{\rho_i} \prod_{j=1}^{l} \rho_j.
\end{multline}
Let $\{x_j\}_{j=1}^{l_1}$ be the real roots, and $\{\alpha_j \pm i\beta_j\}_{j=1}^{l_2}$ be the complex roots $(l_1+2l_2 = l)$.
Then ${\Re(\rho_i) \ge \delta}$ gives:
\begin{multline*}
\sum_{i=1}^{l}\frac{1}{\rho_i} = \sum_{j=1}^{l_1}\frac{1}{x_j} + \sum_{j=1}^{l_2} \frac{\alpha_j + i\beta_j + \alpha_j - i\beta_j}{\alpha_j^2 + \beta_j^2} \\
\le \sum_{j=1}^{l_1}\frac{1}{x_j} + \sum_{j=1}^{l_2} \left( \frac{2}{\alpha_j} \right) \le \frac{l_1}{\delta} + \frac{2l_2}{\delta} = \frac{l}{\delta}.
\end{multline*}
Finally,
\[
\frac{c_0}{c_1} = \left( \sum_{i=1}^l \frac{1}{\rho_i} \right)^{-1} \ge \frac{\delta}{l}.
\]
\end{IEEEproof}

\begin{lemma} \label{lem:suff}
Let $g(\cdot)$ be a real polynomial of degree $l>0$ having a real root, written in the form 
from Lemma~\ref{lem:ness}, such that all ${\Re(\rho_i) > 0}$ and for some ${\delta>0}$, ${\dfrac{c_0}{c_1} \ge \delta}$.
Then, the least real root is at least $\delta$.
\end{lemma}
\begin{IEEEproof}
Using equalities~\eqref{eq:c_0},~\eqref{eq:c_1} from Lemma~\ref{lem:ness},
\[
\frac{c_0}{c_1} = \left( \sum_{i=1}^l \frac{1}{\rho_i} \right)^{-1} \ge \delta.
\]
Then, since all ${\Re(\rho_i) > 0}$, for every real root $x$, we have
\[
\frac{1}{\delta} \ge \sum_{i=1}^l \frac{1}{\rho_i} = \sum_{i=1}^l \frac{\Re(\rho_i)}{|\rho_i|^2} \ge \frac{1}{x} \implies x \ge \delta.
\]
This proves the lemma.
\end{IEEEproof}

\begin{lemma} \label{lem:denominators_positivity}
For the Hurwitz stable polynomial $p$, both $a_{n-1}$ and $\Delta_{n-1}'$ are positive,
and therefore both infimums in the second condition of Theorem~\ref{th:main} are well-defined.
\end{lemma}
\begin{IEEEproof}
For the Hurwitz stable polynomial, all $a_i > 0$. Further, Lemma~\ref{lem:roots} with equality
\eqref{eq:c_1} applied to $\widetilde{\Delta}_{n-1}(\cdot)$ gives $\Delta_{n-1}' > 0$, since for stable
polynomial all roots lie in the left half-plane and $c_l = c_{n(n-1)/2} = 2^{n(n-1)/2} > 0$ by~\eqref{eq:Orlando}.
\end{IEEEproof}

\begin{IEEEproof}[Proof of Theorem~\ref{th:main}]

\textit{Necessity:} The first condition is obvious, so we prove the second. 
Assume a positive $\delta$ as in Definition~\ref{def:uh} exists,
and let $\delta^*$ be the supremum of all such values. 
Then for every $\mathbf{q} \in Q$ and $i$, ${\Re(r_i) \le -\delta^*}$, 
where $\{r_i\}_1^n$ are the roots of $p_\mathbf{q}$. 
For every ${\mathbf{q} \in Q}$, consider polynomials $b_n(\cdot)$
and $\widetilde{\Delta}_{n-1}(\cdot)$ defined by~\eqref{eq:Delta},~\eqref{eq:b}. 
By Lemma~\ref{lem:roots}, both polynomials have roots with real parts at least $\delta^*$. 
Together with representations~\eqref{eq:Delta} and~\eqref{eq:b}, this shows that 
they satisfy the conditions of Lemma~\ref{lem:ness}. Therefore,
\begin{equation} \label{eq:upper-bound}
\frac{\Delta_{n-1}}{\Delta_{n-1}'} \ge \frac{2\delta^*}{n(n-1)} , \ \frac{a_n}{a_{n-1}} \ge \frac{\delta^*}{n}
\end{equation}
for any $\mathbf{q} \in Q$, which implies the second condition of the theorem. 

\textit{Sufficiency:} As $p_\mathbf{q}$ is Hurwitz stable over $Q$,
all $\widetilde{\Delta}_k(0) = \Delta_k > 0$ over $Q$. 
This gives ${\delta^* \ge 0}$. It remains to show that ${\delta^* \ne 0}$.
Polynomial $f_\mathbf{q}$ has roots $\{r_i + \delta\}_1^n$. 
Let us fix an arbitrary $\mathbf{q} \in Q$ and consider the smallest ${\delta = \delta_0(\mathbf{q})}$ 
such that $f_\mathbf{q}$ loses Hurwitz stability. Then there exists $\mu \in \{1, \ldots, n\}$ 
such that $\Re(r_\mu + \delta_0(\mathbf{q})) = 0$, and Lemma~\ref{lem:roots} gives ${b_n(\delta_0(\mathbf{q})) = 0}$ 
for real $r_\mu$ and $\widetilde{\Delta}_{n-1}(\delta_0(\mathbf{q})) = 0$ for the complex one. 
Indeed, for the complex case, we have 
\[ \delta_0(\mathbf{q}) = -\Re(r_\mu) = -\frac{r_\mu + \overline{r_\mu}}{2} \]
is a root of $\widetilde{\Delta}_{n-1}(\cdot)$. The condition that $\delta_0(\mathbf{q})$ is the smallest value 
gives $\delta_0(\mathbf{q}) = \delta^*_{n-1}(\mathbf{q})$. Similarly, for the real case, we have $\delta_0(\mathbf{q}) = \delta^*_n(\mathbf{q})$.
Since for ${\delta < \delta_0(\mathbf{q})}$ all ${\widetilde{\Delta}_k(\delta) > 0}$,
${k=\overline{1,n-1}}$ and ${b_n(\delta) > 0}$, we conclude
\begin{equation} \label{eq:delta_k-ge-min}
 \delta^*_k(\mathbf{q}) \ge \min\{\delta^*_{n-1}(\mathbf{q}),
 \delta^*_n(\mathbf{q})\}, \quad k=\overline{1,n-2}. 
\end{equation}
As $\delta_0(\mathbf{q})$ exists for every polynomial $p_\mathbf{q}$, 
at least one of $\widetilde{\Delta}_{n-1}(\cdot)$ or $b_n(\cdot)$ has a real root.
Since by Lemma $\ref{lem:roots}$ both polynomials $b_n(\cdot)$ and $\widetilde{\Delta}_{n-1}(\cdot)$ 
have roots in the right half-plane, the conditions of Lemma~\ref{lem:suff} are verified for the one that has a real root. 
Therefore, since we set ${\delta^*_k(\mathbf{q}) = +\infty}$ for those $\widetilde{\Delta}_k(\cdot)$ that do not have real roots, both inequalities
${\delta^*_{n-1}(\mathbf{q}) \ge \varepsilon_1}$ and ${\delta^*_n(\mathbf{q}) \ge \varepsilon_2}$ hold. 
Denote $ \varepsilon=\min\{ \varepsilon_1, \varepsilon_2 \}$. 
Hence, from~\eqref{eq:delta_star},~\eqref{eq:delta_k-ge-min}:
\begin{equation} \label{eq:lower-bound}
\delta^* = \inf_Q \min_k \delta^*_k(\mathbf{q}) \ge \varepsilon > 0.
\end{equation}
\end{IEEEproof}

\begin{corollary}[Proof of bounds from Remark \ref{rem:delta-star-estimates}] \label{col:delta-estimates}
  In the proof of sufficiency, we derive an explicit lower bound \eqref{eq:lower-bound}.

  Using estimates \eqref{eq:upper-bound} from the proof of necessity, we have for $n \ge 3$:
  \begin{equation*}
    \varepsilon \ge \min \left\{ \frac{2\delta^{*}}{n(n-1)}, \, \frac{\delta^{*}}{n} \right\} = \frac{2\delta^{*}}{n(n-1)} > 0.
  \end{equation*}
  Hence, $\varepsilon \le \delta^{*} \le \dfrac{n(n-1)}{2} \varepsilon$.
  For $n=2$: $\varepsilon \le \delta^{*} \le 2\varepsilon$. Thus, the two-sided estimates for $\delta^{*}$ are obtained.
\end{corollary}

\bibliographystyle{IEEEtran}
\bibliography{references}

\end{document}